\documentclass[a4paper]{amsart}
\usepackage{mainstyle}
\title{The signature of manifold bundles modulo powers of two}

\crefname{mainthm}{Theorem}{Theorems}
\crefname{mainconjecture}{Conjecture}{Conjectures}

\author[Sacha Goldman]{Sacha Goldman} 
\author[Jonathan Sejr Pedersen]{Jonathan Sejr Pedersen} 
\author[Marco Volpe]{Marco Volpe} 
\address[Sacha Goldman]{University of Toronto, Department of Mathematics, 40 St. George St., Toronto, Ontario, M5S 2E4, Canada}
\address[Jonathan Sejr Pedersen]{Institute for Advanced Study, 1 Einstein Dr., Princeton, New Jersey, 08540, United States of America}
\address[Marco Volpe]{JGU Mainz, Institute of Mathematics, Mainz, Germany}

\usepackage{microtype}

\newcommand{\Catp}{\mathrm{Cat}^{\mathrm{p}}}
\newcommand{\Cath}{\mathrm{Cat}^{\mathrm{h}}}

\newcommand{\An}{\mathrm{An}}
\newcommand{\Pic}{\mathrm{Pic}}
\newcommand{\PIC}{\mathrm{PIC}}

\newcommand{\PD}{\mathrm{PD}}

\begin{document}

\begin{abstract}
We give a new and simple proof of a theorem of Rovi that the signature of a manifold bundle is multiplicative modulo $8$, if the bundle has trivial monodromy with $\Z/4$-coefficients. Our proof holds more generally for any local system of symmetric bilinear forms on a Poincar\'e duality anima. Our main technical contribution is a construction of transfer maps for the $\L$-theory of local systems in the framework of Hermitian K-theory of Poincar\'e $\infty$-categories. We deduce our main result by combining an up-down formula for our transfer maps with a partial computation of the zeroth symmetric $\L$-group of $\Z/4$. Rovi's theorem  represents a special case of a combined conjecture of Klaus--Teichner and Land. We provide a counterexample to Land's generalization.
\end{abstract}

\maketitle
\vspace{-1.5em}

\section*{Introduction}

The signature $\sigma(M)$ of a smooth closed oriented manifold $M$ is the simplest oriented cobordism invariant, and it is a fundamental invariant in surgery theory. For a simply connected Poincar\'e duality anima $X$ of dimension $4d \geq 5$, the obstruction to surgering a map $M \to X$ into a homotopy equivalence is given by $\sigma(X) - \sigma(M)$. 

A natural question is how the signature behaves for fibre bundles. An early result of \cite{CHS} showed that for a bundle $E \to B$ with $2n$-dimensional fibre $F$ such that the monodromy action on the free part of the middle dimensional cohomology $H^n(F)_{\mathrm{free}}$ is trivial, the signature is \emph{multiplicative}, meaning $\sigma(E)=\sigma(F)\sigma(B)$. Without the monodromy assumption, the signature is not multiplicative \cite{atiyahsign,kodairesign,hirzebruchsign}. The relation between the signature and the Euler characteristic, together with Meyer's early work on the signatures of surface bundles over surfaces \cite{Meyer1973}, made it clear that there might be hope for multiplicativity of signatures modulo powers of two. An instance of multiplicativity modulo $8$, under appropriate assumptions on the monodromy action of $\pi_1(B)$ on the cohomology of $F$, was originally announced by Klaus and Teichner \cite{klausteichner}. After a mistake was found in \cite{klausteichner}, they conjectured that their main result still held true in private communication to the authors of \cite{multmod4}. The conjecture of Klaus-Teichner was later generalized by Land \cite{Land2023BIRS} as follows.

\begin{mainconjecture}[Land, generalizing Klaus--Teichner]\label{conj:l}
    If the monodromy action on $H^{n}(F)_{\mathrm{free}}\otimes \Z/2^k$ is trivial, then $\sigma(E) \equiv \sigma(F)\sigma(B) \mathrm{\ mod \ } 2^{k+2}$.
\end{mainconjecture}

The only partial results are when $k = 0$ and $k = 1$. For $k=0$ for PL bundles this is \cite{multmod4}, which has been extended to Poincar\'e duality bundles with finite fibres in \cite{familysignature}. For $k = 1$ Rovi proved the weaker result that $\sigma(E) \equiv \sigma(F)\sigma(B) \pmod{8}$ provided the monodromy action on $H^{n}(F)_{\mathrm{free}}\otimes \Z/4$ \cite{rovi}, using the case $k=0$ as input. We give a generalization of Rovi's result to local systems which do not necessarily come from maps of animae.

\begin{mainthm}\label{mainmod8theorem}
	Let $X$ be a connected oriented Poincar\'e duality anima and let $\mathcal L$ be a derived local system of $2n$-dimensional $\Z$-valued unimodular symmetric bilinear forms on $X$, such that the monodromy action on $(\mathcal L_n)_{\mathrm{free}}$ is trivial. Then $\sigma(X ; \mathcal L) \equiv \sigma(X)\sigma(\mathcal L) \mathrm{\ mod \ } 8.$
\end{mainthm}

Here $\sigma(X ; \mathcal L)$ is the signature of $X$ with coefficients in $\mathcal L$ and $\sigma(\mathcal L)$ is the signature of the underlying symmetric bilinear form of a stalk of $\mathcal{L}$. A bundle $E \to B$ of Poincar\'e duality spaces with $2n$-dimensional Poincar\'e duality fibre $F^{2n}$ always provides such a derived local system of forms by taking cohomology.

The argument for \cref{mainmod8theorem} is much simpler than Rovi's. In particular, it does not rely on the multiplicativity of the signature mod $4$, the proof of which is somewhat complicated for Poincar\'e duality animae. We obtain Rovi's result as the specialization of a general statement about multiplicativity of signatures with coefficients in a commutative ring spectrum. This specialization requires us to partially understand $\L_0^\us(\Z/4)$. Since $\Z/4$ has infinite global dimension, many standard techniques for computing this group do not apply. We overcome this difficulty by mapping $\L_0^\us(\Z/4)$ into the zeroth homotopy group of the Tate construction of a suitable truncation of $\K(\mathbb{Z}/4)$, which we compute explicitly and identify, as a ring, with $\Z/8$. Our general theorem also simultaneously gives a new proof of Chern--Hirzebruch--Serre's theorem \cite{CHS} about integral multiplicativity. 

Throughout the paper, we will work in the framework for Hermitian $\K$-theory laid out by \cite{9authors1, 9authors2, 9authors3, 9authors4}. Our main contributions enabling our general multiplicativity result are a construction of Poincar\'e transfer maps for categories of local systems (see \cref{theorem:transfers}), and an ``up-down'' formula (see \cref{prop:fmodulemap}). We expect that these contributions will be useful for other purposes.

The techniques used in the proof of \cref{mainmod8theorem} also suggested to us that \cref{conj:l} was unlikely to be true. We conclude the paper by exhibiting counterexamples to this conjecture.

\begin{mainthm}\label{maincounterexampletheorem}
	For every $k$ there exists a bundle of surfaces $\Sigma_{g}$ over a surface $ M \to \Sigma_{g'}$ such that the monodromy action on $H^{*}(\Sigma_{g} ; \Z/2^k)$ is trivial with $\sigma(M) = 16$.
\end{mainthm}

\begin{acknowledgements}
	We would like to thank Markus Land for pointing us to \cite{nicolaswittgroups} and Az\'elie Picot for making us aware of \cite{cnossentwistedambidexterity}. We also thank Ishan Levy and Ismael Sierra for insightful conversations about some of the computations in \cref{subsection:multresults}. Finally, we are grateful to Alexander Kupers and Oscar Randal-Williams for helpful conversations related to this article.

    SG acknowledges the support of an Ontario Graduate Scholarship and a NSERC Canadian Graduate Research Scholarship -- Doctoral 612181-2026. JSP thanks the Institute for Advanced Study and an anonymous donor for their support. MV acknowledges the support of CRC 1785 Generalised Motivic Methods in Geometry.
\end{acknowledgements}

\begin{aidisclosure}
    The proof of the generalization of Rovi's theorem, which constitutes the main result of this paper, was conceived by the authors around the beginning of 2025. This was at a time when large language models were not yet capable of producing research level mathematics. The idea of a counterexample to \cref{conj:l} following the work of Benson--Campagnolo--Ranicki--Rovi \cite{Benson2018} came more recently from the output of a large language model. The output of the model contained some small errors and a significant amount of unnecessary complexity compared to what we present in \cref{subsection:counterexample}. Our improved counterexample also works for a much smaller value of $k$ and occurs in the lowest possible dimension where a counterexample is possible. No AI was used in the remainder of the paper.
\end{aidisclosure}

\setcounter{tocdepth}{1}
\tableofcontents

\subsection*{Conventions}

By \emph{category} we mean $(\infty,1)$-category. If $\C$ is a category then we write $\C^\omega$ for the full subcategory of compact objects, and if $\C$ is equipped with a symmetric monoidal structure, we write $\C^{\mathrm{dual}}$ for the full subcategory of dualizable objects. We let $\An$ denote the category of animae, and $\Sp$ the category of spectra.

Let $A$ be a commutative algebra object in a symmetric monoidal category $\C$. When $\C=\Sp$, equipped with the smash product, we refer to $A$ as a \emph{commutative algebra}. We write $\Mod_A(\C)$ (or simply $\Mod_A$ if $\C$ is apparent) for category of $A$-modules, we write $\PIC(A)$ the full subcategory of invertible $A$-modules, and $\Pic(A)$ for the groupoid core thereof. 

If $X$ is an anima and $\C$ is any category, we write $\C^X \coloneq \Fun(X, \C)$, and refer to this as the category of ($\C$-valued) \emph{local systems} on $X$. If $\C$ is symmetric monoidal, the category $\C^X$ is endowed with the pointwise tensor product, which makes it symmetric monoidal. For every map of animae $f\colon X \to Y$ and $\C$ admitting anima indexed colimits, the restriction functor $f^*$ has both a left and a right adjoint given by Kan extensions. We denote these as
% https://q.uiver.app/#q=WzAsMixbMCwwLCJcXE1vZF9BXlkiXSxbMiwwLCJcXE1vZF9BXlgiXSxbMCwxLCJmXioiLDFdLFsxLDAsImZfKiIsMCx7Im9mZnNldCI6LTMsImN1cnZlIjotMX1dLFsxLDAsImZfISIsMix7Im9mZnNldCI6MywiY3VydmUiOjF9XSxbMiw0LCIgXFxwZXJwIiwxLHsic2hvcnRlbiI6eyJzb3VyY2UiOjIwLCJ0YXJnZXQiOjIwfSwic3R5bGUiOnsiYm9keSI6eyJuYW1lIjoibm9uZSJ9LCJoZWFkIjp7Im5hbWUiOiJub25lIn19fV0sWzMsMiwiIFxccGVycCIsMSx7InNob3J0ZW4iOnsic291cmNlIjoyMCwidGFyZ2V0IjoyMH0sInN0eWxlIjp7ImJvZHkiOnsibmFtZSI6Im5vbmUifSwiaGVhZCI6eyJuYW1lIjoibm9uZSJ9fX1dXQ==
$$\begin{tikzcd}
	{\C^Y} && {\C^X}.
	\arrow[""{name=0, anchor=center, inner sep=0}, "{f^*}"{description}, from=1-1, to=1-3]
	\arrow[""{name=1, anchor=center, inner sep=0}, "{f_*}", shift left=3, curve={height=-6pt}, from=1-3, to=1-1]
	\arrow[""{name=2, anchor=center, inner sep=0}, "{f_!}"', shift right=3, curve={height=6pt}, from=1-3, to=1-1]
	\arrow["{ \perp}"{description}, draw=none, from=0, to=2]
	\arrow["{ \perp}"{description}, draw=none, from=1, to=0]
\end{tikzcd}$$
We denote by $X \colon X \to *$ the unique map to the terminal object. In particular, the functors $X_!$ and $X_*$ simply take the colimit and limit over $X$, respectively. 

By \emph{spherical fibration} on an anima $X$ we mean a map $X \to \Pic(\S)$, or equivalently an object in $\Pic(\Sp^X)$. If $X$ is compact, then $D_X$ will denote its (spectral) dualizing local system, uniquely characterized by the equivalence $X_!(D_X \otimes -) \simeq X_*(-)$. We say that $X$ is a \emph{Poincar\'e duality anima} (PD-anima) if $D_X$ is a spherical fibration. See \cite[Appendix A]{land2022} for a proof that this agrees with more classical notations of a Poincar\'e duality complex. We let $\An^\PD$ denote the full subcategory of $\An$ spanned by the PD-animas.

We use the foundations for Hermitian $\K$-theory laid out by \cite{9authors1, 9authors2, 9authors3, 9authors4} and we remain consistent with their notation. In particular, $\Cath$ is the category of Hermitian categories and $\Catp$ is the category of Poincar\'e categories. We generally use the letter $\Koppa$ to indicate a quadratic functor, and add decorations to further specify its features. If $(\C, \Koppa)$ is a Poincar\'e category, then $\Pn(\C,\Koppa)$ will denote the Poincar\'e objects of $(\C, \Koppa)$. $(\C, \Koppa)^\natural$ will denote the idempotent completion of $(\C, \Koppa)$. $\L$-theory will be a functor from the category Poincar\'e categories to the category of spectra. We sometimes shorthand $\L(\C,\Koppa)$ by omitting the $\Koppa$ and moving the relevant decorations to $\L$, e.g. $\L(\Z, \Koppa^\us)$ becomes $\L^\us(\Z)$. If $x \in \Pn(\C, \Koppa[n])$ we write $[x]$ for the homotopy class $\S^n \to \L(\C, \Koppa)$, similarly if $f$ is a Poincar\'e functor we write $[f]$ for the induced functor on $\L$-theory. 

\section{Poincar\'e structures on local systems}\label{section:poinstrs}

\subsection{The visible Poincar\'e structure} 

We begin by discussing the universal Poincar\'e structure on the category of local systems, allowing for a twist by a spherical fibration. 

\begin{lemma}\label{lemma:picS}
    There is a functor $$(\Sp^\omega, \Koppa^\uv_{(-)}) \colon \PIC(\S) \to \Cath$$ whose restriction to $\Pic(\S)$ factors over $\Catp$.
\end{lemma}

\begin{proof}
    By \cite[Remark 1.1.15]{9authors1} the category of quadratic functors $\Fun^\uq(\Sp^{\omega})$ is stable and cocomplete. Hence, there is a unique colimit preserving functor $\Sp\to\Fun^\uq(\Sp^{\omega})$ sending $\mathbb{S}$ to the universal quadratic functor $\Koppa^\uu=\Koppa^\uv_{\mathbb{S}}$. Restricting gives the desired functor. The remaining assertion in the lemma follows immediately from \cite[Lemma 4.4.2, Remark 4.4.6]{9authors1}.
\end{proof}

\begin{definition}[{\cite[Definition 4.4.4, Proposition 6.1.9]{9authors1}}]\label{definition:visiblestr}
    Let $X$ be an anima with a spherical fibration $\xi$. We write $\mathcal F^\uv_\xi$ for the family of Poincar\'e categories given by composing $\xi$ with the functor above $$X \to \Pic(\S) \to \Catp.$$ We define the \emph{($\xi$-twisted) visible Poincar\'e structure}
    $$((\Sp^X)^\omega, \Koppa^\uv_\xi) \coloneqq (X_! \mathcal{F}^\uv_\xi)^\natural.$$
    If $\xi = \S_X$ we just write $\mathcal{F}_X^\uv$ and omit $\xi$ entirely from the quadratic functor, writing $\Koppa^\uv$.
\end{definition} 

We begin by explaining how to coherently encode the functoriality of twisted visible structures.

\begin{lemma}\label{lemma:functvisible}
    The twisted visible structure upgrades to a functor $$((\Sp^{(-)})^\omega,\Koppa_{(-)}^\uv)\colon\int_{\An}\Fun(-,\PIC(\Sp)) \to \Cath.$$ Moreover, the restriction of the functor to $\An_{/\Pic(\Sp)}$ factors through $\Catp$.
\end{lemma}

\begin{proof}
    Write $\mathrm{const}_{\Cath} \colon \An^{\op}\to\mathrm{CAT}$ for the constant functor. By \cite[Theorem B]{HaugsengHebestreitLinskensNuiten} taking colimits gives an oplax natural transformation $\Fun(-,\Cath)\Rightarrow \mathrm{const}_{\Cath}$, and by precomposition we obtain $\Fun(-,\PIC(\Sp))\Rightarrow \mathrm{const}_{\Cath}$. By \cite[Theorem E]{HaugsengHebestreitLinskensNuiten}, passing to cartesian unstraightenings and composing with idempotent completions in the target provides the desired functor.
\end{proof}

\begin{example}\label{example:lowershreikfunc}
    Unwrapping this proposition, we see that if $(X, \xi_X)$ and $(Y, \xi_Y)$ are animae with spherical fibration, then a map $f \colon X \to Y$ along with an equivalence $\xi_X \xrightarrow{\simeq} f^* \xi_Y$ upgrades $f_!$ into a Poincar\'e functor $$((\Sp^X)^\omega, \Koppa^\uv_{\xi_X}) \to ((\Sp^Y)^\omega, \Koppa^\uv_{\xi_Y})$$ recovering the functoriality described by \cite[Remark 4.4.6]{9authors1}.
\end{example}

In the case that $X$ is a PD-anima, the dualizing local system $D_X$ is a spherical fibration and thus gives a twisted Poincar\'e structure. We would like to upgrade the $D_X$-twisted visible structure to a functor in homotopy equivalences of Poincar\'e duality animae.  For this purpose, we make use of the theory of relative dualizing complexes from \cite{cnossentwistedambidexterity}. We recall the definition and some of the main properties for the reader's convenience.

\begin{definition}
	For a map of animae $f\colon X\to Y$, we define the \emph{relative dualizing complex} $D_f$ as $p_*\Delta_!\S_X$, where $p$ is the projection $X\times_Y X \to X$ and $\Delta$ is the diagonal map $\Delta\colon X\to X\times_Y X$. We say that $f$ is a \emph{PD-fibration} if $D_f$ is a spherical fibration.
\end{definition}

The relative dualizing complex is equipped with natural transformation $f_! (D_f\otimes (-))\to f_*(-)$ called the \emph{twisted norm map}. This participates in a twisted ambidexterity equivalence in the following sense.

\begin{lemma}[{\cite[Corollary 3.14]{cnossentwistedambidexterity}}]\label{lem:twistednorm}
	Let $f \colon X \to Y$ be a fibration with compact fibre. Then the twisted norm map $f_!(D_f\otimes (-))\to f_*(-)$ is an equivalence.
\end{lemma}

The relative dualizing complex is stable under base change in the following sense. 

\begin{proposition}[{\cite[Proposition 3.13 (3)]{cnossentwistedambidexterity}}]\label{prop:Dfbasechange}
    Suppose that $f \colon X\to Y$ is a PD-fibration, and let 
    $$
    \begin{tikzcd}
        X'\arrow[r, "g"] \arrow[d, "f'"] & X \arrow[d, "f"] \\
        Y'\arrow[r, ""] & Y,
    \end{tikzcd}
    $$
    be any pullback square in $\An$. Then we have $g^* D_f\simeq D_{f'}$, and $g$ is a PD-fibration.
\end{proposition}

\begin{remark}
    An immediate consequence of \cref{prop:Dfbasechange} is that a map is a PD-fibration if and only if all its fibres are PD-animae. 
\end{remark}

\begin{corollary}\label{cor:functorialDX}
    The dualizing local system upgrades to a functor 
    $$D_{(-)}\colon \An^{\PD,\simeq}\to\An_{/\Pic(\Sp)}.$$
\end{corollary}

\begin{proof}
    Let $\pi \colon U^{\PD}\to\An^{\PD,\simeq}$ be the universal Poincar\'e duality fibration, i.e. the unstraightening of the inclusion $\An^{\PD,\simeq}\subseteq\An^{\simeq}$. By \cref{prop:Dfbasechange}, the restriction of $D_\pi$ to each PD-anima $X\to U^{\PD}$ agrees with $D_X$. Therefore, $D_{\pi}$ provides the desired functorial enhancement for $D_X$.
\end{proof}

\begin{corollary}
    The $D_X$-twisted visible Poincar\'e structure upgrades to a functor $$((\Sp^{(-)})^\omega,\Koppa_{D_{(-)}}^\uv)\colon\An^{\PD,\simeq}\to\Catp.$$
\end{corollary}

\begin{proof}
    This is obtained by composing the functors provided respectively in \cref{lemma:functvisible} and \cref{cor:functorialDX}.
\end{proof}

\subsection{The visible signature in families} 

We start by recalling the definition of the \emph{visible signature}. Let $X$ be a PD-anima. One may show that the \emph{Pontryagin--Thom construction} can be used to equip $D_X$ with a canonical $D_X$-twisted visible Poincar\'e form, which we denote by $q_X$.  See \cite[Corollary 4.4.20]{9authors1} and the discussion around it for more details. 

We now want to equip the visible signature with functoriality in homotopy equivalences of Poincar\'e duality animae. Formally, this amounts to providing a point in the limit of the functor
$$X\mapsto\mathrm{Pn}((\Sp^{X})^\omega,\Koppa_{D_{X}}^\uv)$$
constructed in the previous subsection. Write $$p \colon \int_{\An^{\PD,\simeq}}\mathrm{Pn}((\Sp^{(-)})^\omega,\Koppa_{D_{(-)}}^\uv)\to \An^{\PD,\simeq}$$ for the projection.

\begin{proposition}\label{prop:functorialvissign}
    The visible signature upgrades to a section of $p$ $$\An^{\PD,\simeq}\to\int_{\An^{\PD,\simeq}}\mathrm{Pn}((\Sp^{(-)})^\omega,\Koppa_{D_{(-)}}^\uv).$$
\end{proposition}

\begin{proof}
    For a Poincar\'e category $(\C,\Koppa)$ we write $\mathrm{nd}(\Omega^{\infty}\Koppa(-)) \colon \C^\simeq \to \An$ for the functor taking $x$ to the full subanima of $\Omega^{\infty}\Koppa(x)$ spanned by the non-degenerate forms. We construct a section of 
    $$p' \colon\int_{\An^{\PD,\simeq}}\Omega^{\infty}\Koppa_{D_{(-)}}^\uv(D_{(-)})\to\An^{\PD,\simeq},$$ that evidently factors through $$\int_{\An^{\PD,\simeq}}\mathrm{nd}(\Omega^{\infty}\Koppa_{D_{(-)}}^\uv(D_{(-)})).$$ The desired functor is then obtained by composing with the inclusion $$\int_{\An^{\PD,\simeq}}\mathrm{nd}(\Omega^{\infty}\Koppa_{D_{(-)}}^\uv(D_{(-)}))\to\int_{\An^{\PD,\simeq}}\mathrm{Pn}((\Sp^{(-)})^\omega,\Koppa_{D_{(-)}}^\uv).$$

    As in the proof of \cref{cor:functorialDX}, we write $\pi \colon U^{PD}\to\An^{\PD,\simeq}$ for the universal PD-fibration. Recall from the decomposition of $\Koppa^\uv_\xi$ into its linear and bilinear part \cite[Definition 4.4.4]{9authors1} we get $\Koppa_{D_X}^\uv(D_{X})\simeq (X_!D_X)^{\hC}\times_{(X_!D_X)^{\tC}}X_!D_X$. Unraveling the definitions, we see that to provide a section of $p'$, it suffices to give a map $\mathbb{S}_{\An^{\PD,\simeq}}\to(\pi_{!}D_{\pi})^{\hC}$, where the target is equipped with the trivial $\gC$-action. Arguing as in \cite[Corollary 4.4.20]{9authors1}, we see that such a map is provided by the fibrewise Pontryagin-Thom collapse map, given by
    $$\mathbb{S}_{\An^{\PD,\simeq}}\rightarrow  \pi_*\mathbb{S}_{U^{\PD}}\simeq \pi_{!}D_{\pi}$$
    factoring over the homotopy $\gC$-fixed points of the target. %\todo{be a little more careful?} 
    The first map above is the unit of the adjunction $\pi^* \dashv \pi_*$ and the second map is the twisted norm map.
\end{proof}

\subsection{Transfers}

We now proceed to construct transfers in $\L$-theory. These were previously constructed at the level of quadratic $\L$-theory by L\"uck--Ranicki \cite{transfer}. We make no attempt to compare our constructions, but we prove a version of their ``up-down'' formula \cite[Theorem 2.7]{transfer} in \cref{prop:fmodulemap}

\begin{theorem}\label{theorem:transfers}
    Let $f\colon X\to Y$ be a PD-fibration, and let $\xi\colon Y\to\Pic(\Sp)$ be a spherical fibration. Then $D_f \otimes f^* (-)$ upgrades to a Poincar\'e functor
    $$((\Sp^Y)^\omega,\Koppa^\uv_{\xi})\to((\Sp^X)^\omega,\Koppa^\uv_{f^*\xi\otimes D_f}).$$
\end{theorem}

\begin{proof} 
    We have a map given by taking colimits and idempotent completions
    \begin{align*}
        \Hom_{\Fun(Y,\Catp)}(\mathcal{F}^\uv_\xi,f_! \mathcal{F}_{ f^*\xi\otimes D_f}^\uv) \to \Hom_{\Catp}(((\Sp^Y)^\omega,\Koppa^\uv_{\xi}),((\Sp^X)^\omega,\Koppa^\uv_{ f^* \xi \otimes D_f})).
    \end{align*}
    By tensoring with $\xi$ on both sides, we can assume $\xi=\mathbb{S}_Y$. We provide a point on the left-hand side. Unraveling the definitions, we see that we need to give a section of 
    $$\int_{Y}\Pn((\Sp^{X_{(-)}})^\omega, \Koppa^\uv_{D_{X_{(-)}}})\to Y.$$
    But this is provided by composing the straightening of $f$ with the functor constructed in \cref{prop:functorialvissign}. 
\end{proof}

\begin{example}
    If $f \colon X \to Y$ is a PD-fibration with $Y$ a PD-anima, then $X$ is a PD-anima and $D_f \otimes f^*(D_Y) \simeq D_X$. Thus, we get a Poincar\'e functor $$((\Sp^Y)^\omega,\Koppa^\uv_{D_Y})\to((\Sp^X)^\omega,\Koppa^\uv_{D_X}).$$
\end{example}

\subsection{Linear Poincar\'e structures}

For this subsection $A$ will be a commutative algebra. Although we do not use it, we begin with the Poincar\'e structure most analogous to the visible one for spectra for the purpose of highlighting its flaw. 

\begin{definition}{\cite[Variant 4.4.15, Remark 4.4.16]{9authors1}}
    For $X$ a compact anima with spherical fibration $\xi$ we define the Poincar\'e structure $$((\Mod_A^X)^\omega, \Koppa^\uv_\xi) \coloneqq ((\Sp^X)^\omega, \Koppa^\uv_\xi) \otimes A \simeq (\colim_{x \in X} (\Mod_A^\omega, \Koppa^\uv_{x^*\xi}))^\natural.$$
\end{definition}
In the above definition the functor we are taking the colimit of is the composition of $\xi$ with the functor $\PIC(\S) \to \Cath$ given by $\ell \mapsto (\Mod_A^\omega, \Koppa^\uv_{\ell})$. This functor does not factor over $\PIC(A)$ because the definition of $\Koppa^{\uv}_{\ell}$ involves the Tate diagonal. Such a factorization would yield a better covariant functoriality (analogously to \cref{example:lowershreikfunc}), and so we now define a Poincar\'e structures on local systems which remedies this issue.

\begin{lemma}\label{lemma:overpicA}
    There is a lax symmetric monoidal functor $$(\Mod_A^\omega, \Koppa^{\us}_{(-)}) \colon \PIC(A) \to \Cath$$ with the restriction to $\Pic(A)$ landing in $\Catp$.
\end{lemma}

\begin{proof}
    This map is given by a composition 
    $$\PIC(A) \to \Mod_A \to \Fun^\us(\Mod_A^\omega) \to \Fun^\uq(\Mod_A^\omega) \to \Cath$$
    and we claim that each map is lax symmetric monoidal where the monoidal structure on $\Fun^\us(\Mod_A^\omega)$ and $\Fun^\uq(\Mod_A^\omega)$ are as described in \cite[\S 5.3]{9authors1}. The symmetric monoidality of the first map is automatic. The map $\Mod_A \to \Fun^\us(\Mod_A^\omega)$ is given by taking $X$ to $\Hom(- \otimes -, X)$. Under the symmetric monoidal equivalence $\Fun^\us(\Mod_A^\omega)\simeq (\Mod_{A\otimes_{\mathbb{S}}A}^{\omega})^{\hC}$ provided by \cite[Lemma 5.4.6]{9authors1}, the previous functor corresponds to the restriction of scalars along the multiplication map $A\otimes_{\mathbb{S}}A\to A$, which is evidently lax symmetric monoidal. The third map is the right adjoint of the strongly monoidal functor $\Fun^\uq(\Mod_A^\omega) \to \Fun^\us(\Mod_A^\omega)$ (see \cite[Eq. 123]{9authors1}) taking a symmetric bilinear functor $\mathrm B$ to $\mathrm B^{\hC}$. The lax symmetric monoidality of the final functor is by definition (see \cite[Eq. 120]{9authors1}). The remaining assertion follows from \cite[Proposition 3.1.6]{9authors1}
\end{proof}

\begin{definition}[{\cite[Variant 4.4.15, Remark 4.4.16]{9authors1}}]
    Let $X$ be an anima with invertible $A$-local system $\xi \colon X \to \Pic(A)$. Let $\mathcal F^{\us}_\xi$ denote the family of Poincar\'e categories $$X \to \Pic(A) \to \Catp$$ and define the ($\xi$-twisted) symmetric Poincar\'e structure 
    $$((\Mod_A^X)^\omega, \Koppa^{\us}_\xi) \coloneqq (X_! \mathcal{F}^{\us}_\xi)^\natural.$$
    If $\xi = A_X$ we just write $\mathcal{F}^\us_X$ and omit $\xi$ entirely from the quadratic functor, writing $\Koppa^{\us}$.
\end{definition}

\begin{remark}
    By tensoring, \cref{theorem:transfers}, also provides transfers for the symmetric Poincar\'e structure.
\end{remark}

\begin{lemma}\label{lemma:functgeqm}
    The symmetric Poincar\'e structure upgrades to a functor $$((\Mod_A^{(-)})^\omega,\Koppa_{(-)}^{\us})\colon\int_{\An}\Fun(-,\PIC(A)) \to \Mod_{(\Mod_A^\omega, \Koppa^\us)}(\Cath).$$ Moreover, the restriction of the functor to $\An_{/\Pic(A)}$ factors through $\Mod_{(\Mod_A^\omega, \Koppa^\us)}(\Catp)$.
\end{lemma}

\begin{proof}
    This is exactly the proof of \cref{lemma:functvisible} using \cref{lemma:overpicA} as input.
\end{proof}

\begin{example}
    This gets unwrapped analogously to \cref{example:lowershreikfunc}.
\end{example}

\subsection{Commutative algebra and module structures}\label{subsection:commutativealg}

For this section $A$ continuous to be a commutative algebra. If $D_f$ is the dualizing local system for a map $f$, we denote $D_f \otimes A$ by $D_f^A$.

\begin{lemma}
    Let $f \colon X \to Y$ be a PD-fibration. Then the transfer map (before taking colimits) $$\mathcal F_Y^\us \to f_! \mathcal F_{D_f^A}^\us$$ is a $\mathcal F_Y^\us$-module map.
\end{lemma}

\begin{proof}
    $\mathcal F_Y^\uv$ is the unit of $\Fun(Y, \Catp)$ and so the map $\mathcal F_Y^\uv \to f_! \mathcal F_{D_f}^\uv$ is a module over it. Now we can just tensor everything with the $(\Mod_A^\omega, \Koppa^\us)$, which is also a commutative algebra.
\end{proof}

\begin{lemma}
    Let $f \colon X \to Y$ be a map of animae with invertible $A$-local systems $\xi_X$ and $\xi_Y$ respectively. Then the map  $$f_! \mathcal F^\us_{\xi_X} \to \mathcal F^\us_{\xi_Y}$$ is a $\mathcal F_Y^\us$-module map.
\end{lemma}

\begin{proof}
    Straightening the map of animae with invertible $A$-local systems we get a map $$(y \mapsto (X_y, X_y^* \xi_X)) \to (y \mapsto (y, y^*\xi_Y))$$ in $\Fun(Y, \int_\An \Fun(-, \Pic(A))).$ Composing with the functor of \cref{lemma:functgeqm} we get a map of objects in $\Fun(Y, \Mod_{(\Mod_A^\omega, \Koppa^\us)}(\Catp))$. Here the unit is $\mathcal F^\us_Y$ and we get the desired result.
\end{proof}

Now suppose that $Y$ is Poincar\'e. We have that $Y_* \mathcal F_X^\us$ gives us the Poincar\'e category $((\Mod_A^X)^\mathrm{dual}, \Koppa^\us_{D_Y^A})$ \cite[C.2.1]{9authors4}. Because taking limits is lax monoidal, this is a commutative algebra object in $\Catp$.

\begin{theorem}\label{prop:fmodulemap}
	Let $A$ be a commutative algebra. Let $f\colon X \to Y$ be a PD-fibration with $Y$ a PD-anima and let $\xi$ be an invertible $A$-local system on $Y$ with $D_f^A \simeq f^* \xi$. Then the composition of Poincar\'e functors $$((\Mod_A^Y)^\omega , \Koppa^\us) \xrightarrow{D_f \otimes f^*} ((\Mod_A^X)^\omega, \Koppa^\us_{D_f}) \xrightarrow{f_!} ((\Mod_A^Y)^\omega, \Koppa^\us_{\xi})$$
    is equivalent, as a Poincar\'e functor, to tensoring with $f_! D_f^A$. Moreover this is a module map over $((\Mod_A^X)^\mathrm{dual}, \Koppa^\us_{D_Y^A})$.
\end{theorem}

\begin{proof}    
    By the above lemmas the composition $$\mathcal{F}^\us_Y \to f_! \mathcal{F}_{D_f^A}^\us \to \mathcal{F}_{\xi}^\us$$ is a $\mathcal{F}^\us_Y$-module map. Because we have a module map from the unit, this gives a map $Y \to (\Catp)^{(\Sp^\omega, \Koppa^\uu)/}$. Unwrapping this is $y \mapsto (f_y)_! D_{X_y}$ and map above is given by tensoring.

    Now the counit $Y^*Y_* \mathcal F_Y^\us \to \mathcal F_Y^\us$ is a commutative algebra map, and thus all the diagrams above become diagrams in modules over $Y_* \mathcal F_Y^\us$. We now apply $X_!$, to the equivalence described in the preceding paragraph. Since $\Catp$ is presentable \cite[Proposition B.2.1]{9authors4}, monoidal, and the tensor product commutes with colimits \cite[6.2.17]{9authors1} in the category of modules are computed in the underlying category \cite[Corollary 4.2.3.7]{HA}. Applying idempotent completion completes the proof.
\end{proof}

\begin{remark}
    All the results and proof in this section also go through for the visible Poincar\'e structure in the case that $A$ is the sphere spectrum. 
\end{remark}

\section{Multiplicativity of signatures}\label{section:multsigns}

\subsection{Multiplicativity with coefficients}

We will now use our setup to study the signatures of PD-fibrations. For this subsection $A$ will be a commutative algebra.

\begin{definition}
    We say that a PD-fibration $f \colon X \to Y$ is \emph{$A$-orientable} if $D_f^A$ is abstractly equivalent to $A_X[n]$. A choice of such an equivalence is an \emph{$A$-orientation}. If $Y \simeq *$ then we say that these are properties/data for $X$ rather than $f$.
\end{definition}

\begin{remark}
    The fibre of an oriented PD-fibration is an oriented PD-anima using \cref{prop:Dfbasechange}.
\end{remark}

\begin{remark}
    In the case where $A = \Z$ this is the usual notion of orientability. Every PD-anima is $\Z/2$-orientable.     
\end{remark}

\begin{example}
    Let $Y$ be an anima equipped with a spherical fibration $\xi$, and let $f \colon X \to Y$ be an $A$-oriented PD-fibration. Then $f_!$ upgrades to a Poincar\'e functor $$((\Mod_A^X)^\omega, \Koppa^{\us}_{D_f \otimes f^*\xi}) \to ((\Mod_A^Y)^\omega, \Koppa^{\us}_{\xi[n]}).$$
\end{example}

\begin{definition}\label{definitionAsignature}
    Let $X$ be an $A$-oriented PD-anima of formal dimension $n$. Let $$\mathcal L \in \Pn((\Mod_A^X)^\omega, \Koppa^\us_{D_X^A[m]}).$$ We define the \emph{$\mathcal L$-twisted $A$-signature} of $X$ to be $$\sigma_A(X; \mathcal L) \coloneqq [X_! \mathcal{L}] \in \L_0(\Mod_A^\omega, \Koppa^\us_{A[n + m]}) \simeq \L_{n + m}^\us(A).$$ Taking $\mathcal L$ to be $D_X^A$ we just call this the \emph{A-signature} and we denote it $\sigma_A(X)$.
\end{definition}

\begin{remark}
For $A = \Z$ and $n = 4k$ this agrees with the usual definition of the signature, as explained in \cite[Section 4.8]{familysignature}: By doing surgery below the middle dimension, the element $(D_X,q_X)$ is cobordant to (the suspension of) an element in $\Fun(X,\Sp)^\heartsuit$ with the pointwise $t$-structure. An element of the heart is a classical local system of abelian groups, and for $(D_X,q_X)$ this is the usual local system $H^{2k}(X;\Z^w)$ with coefficients in the orientation sheaf and the (twisted) intersection form. Since $X$ was assumed orientable, this agrees with $H^{2k}(X;\Z)$ with the usual intersection form. For this reason, when $A = \Z$ we omit it from the notation.
\end{remark}

\begin{theorem}\label{theorem:Amultiplicativity}
    Let $X$ be an $A$-oriented PD-anima of dimension $n$. Let $\mathcal L \in \Pn((\Mod_A^X)^\omega, \Koppa^\us_{D_X^A[m]}).$ Suppose that $[\mathcal L] \simeq [X^*x^*\mathcal L]$ where $x$ is a point in $X$. Then $\sigma_A(X; \mathcal L) = \sigma_A(X) [x^*\mathcal L]$ in $\L^\us(A)$.
\end{theorem}

\begin{remark}
    The condition above that $[\mathcal L] \simeq [X^*x^*\mathcal L]$ is a monodromy condition. In the following subsection we will use algebraic surgery to simplify this condition in the case that $A$ is a classical ring.
\end{remark}

\begin{proof}
    We simply apply the Poincar\'e functor $B_!$ to both sides of the equivalence $[\mathcal L] \simeq [X^*x^*\mathcal L]$ and examine the resulting classes in $\L_{n+m}^\us(A)$. The righthand side is just $\sigma_A(X ;\mathcal L)$. For the righthand side we use \cref{prop:fmodulemap} to see that $X_! (D_X^A \otimes X^* x^* \mathcal L) \simeq X_! D_X^A \otimes x^* \mathcal L$. Because $\L$-theory is lax-monoidal \cite[Theorem E]{9authors4} we get the desired result.
\end{proof}

\subsection{Multiplicativity results}\label{subsection:multresults}

We now combine our methods with algebraic surgery. Our main interest is local systems of forms coming from PD-fibrations. A result of Meyer (see e.g. \cite[Section 2.4]{familysignature} for an account of Meyer's result) is that if the fibre is odd dimensional, then the signature of the total space is $0$. We thus restrict our focus to local systems which are $[2m]$-shifted Poincar\'e, as this makes the algebraic surgery cleaner.

\begin{theorem}\label{theorem:generalizedCHS}
    Let $X$ be a connected oriented PD-anima of dimension $n$. Let $\mathcal L \in \Pn((\Mod_\Z^X)^\omega, \Koppa^\us_{D_X^\Z[2m]})$. If the action of $\pi_1(X)$ on $(\mathcal L _m)_{\mathrm{free}}$ is trivial, then $\sigma(X; \mathcal L)=\sigma(X)[x^*\mathcal L]$.
\end{theorem}

Above we use $\mathcal L_m$ to denote the local system of abelian groups obtained by the composition $X \xrightarrow{\mathcal L} \Mod_\Z \xrightarrow{\pi_m} \mathrm{Ab}$. This factors over $\pi_1(X)$ because the target is a $(1,1)$-category.

\begin{proof}
    By \cref{theorem:Amultiplicativity} we just need to provide an equivalence $[\mathcal L] \simeq [X^*x^*\mathcal L]$. We preform algebraic surgery using weight structures, as described in \cite{Hebestreit_2026}. %\todo{be a little more careful?} 
    As in \cite[Section 4.8]{familysignature}, we find a bordism demonstrating $[\mathcal L] \simeq [(\mathcal L _m)_{\mathrm{free}}[m]]$. Thus we need an equivalence $[(\mathcal L _m)_{\mathrm{free}}[m]] \simeq [X^* (x^*\mathcal L_m)_{\mathrm{free}}[m]]$, which is exactly provided by our monodromy assumption.
\end{proof}

If $E \xrightarrow{f} B$ is a oriented PD-fibration over a connected oriented PD-anima, then $f_!D_E$ provides the local system $\mathcal L$. Unwinding the above we get the following.

\begin{corollary}[\cite{CHS}]
    Let $E \xrightarrow{f} B$ be an oriented PD-fibration over an oriented connected PD-anima $B$ with $2m$-dimensional fibre $F$. If the action of $\pi_1(B)$ on $H^{m}(E_b)_{\mathrm{free}}$ is trivial, then $\sigma(E)=\sigma(B)\sigma(F)$.
\end{corollary}

We get a particularly nice result for the $\Z/4$-signature. 

\begin{theorem}\label{theorem:generalizedRovi}
    Let $X$ be a connected oriented PD-anima of dimension $n$. Let $\mathcal L \in \Pn((\Mod_\Z^X)^\omega, \Koppa^\us_{D_X^\Z[2m]})$. If the action of $\pi_1(X)$ on $( \mathcal L_m)_{\mathrm{free}} \otimes \Z/4$ is trivial, then $\sigma_{\Z/4}(\mathcal L)=\sigma_{\Z/4}(X)[x^*\mathcal L \otimes \Z/4]$.
\end{theorem}

\begin{proof}
    This follows from applying the algebraic surgery in the proof of \cref{theorem:generalizedCHS} and then reducing from $\Z$ to $\Z/4$.
\end{proof}

This becomes interesting in light of the following.

\begin{proposition}\label{proposition:mod8dedection}
    For any $k$ there is a composition $$\Z \cong \L^{\us}_{4k} \to \L^\us_{4k}(\Z/4) \to \Z/8,$$ given by reduction modulo $8$ i.e. the $\Z/4$-signature (in the sense of \cref{definitionAsignature}) detects the signature modulo $8$.   
\end{proposition}

Unfortunately, our proof here is somewhat involved and will require some intermediate calculations, so we give our punchline first. Rovi \cite{rovi} identifies an obstruction to multiplicativity modulo $8$ in terms of a certain quadratic refinement. This is achieved by relying on the signature difference already being divisible by $4$ (see \cite{multmod4, familysignature}). When the $\Z/4$-monoromy is trivial, Rovi shows this obstruction vanishes and so the signature difference is divisible by $8$. The previous two results recover Rovi's, and provide the generalization of \cref{mainmod8theorem}.

\begin{corollary}[\cite{rovi}]
    Let $E \xrightarrow{f} B$ be an oriented PD-fibration over an oriented connected PD-anima $B$ with $2m$-dimensional fibre $F$. If the action of $\pi_1(B)$ on $H^{m}(E_b)_{\mathrm{free}} \otimes \Z/4$ is trivial, then $\sigma(E) \equiv \sigma(B)\sigma(F) \mathrm{\  mod \ } 8$.
\end{corollary}

We now return to complete the promised intermediate calculations. This will require us to calculate that $\pi_0 (\tau_{\leq 2} \K(\Z)^{\tC})$ is cyclic of order $8$. Part of $K(\Z)$ being a commutative algebra in $C_2$-spectra, is that the unit map $\S \to \K(\Z)$ is $\gC$-equivariant for the trivial action on $\S$. The unit map is also $2$-connected hence it induces a $\gC$-equivariant equivalence $\tau_{\leq 2}\S \to \tau_{\leq 2}\K(\Z)$. We find it more convenient to work with the former.

We thank Ishan Levy for pointing out the following argument, simplifying our original proof.

\begin{lemma}\label{lem:1trunc}
    $\pi_0((\tau_{\leq 1} \S)^{\tC})\cong \Z/4$.
\end{lemma}
\begin{proof}
Since $\eta^2 =0 \in \pi_2(\ku)$, we get a ring map $\S/\!\!/ \eta^2 \to \ku$, where the source is the quotient in commutative algebras. Since $\tau_{\leq k}$ is lax symmetric monoidal \cite[Example 2.2.1.1]{HA}, this induces a ring map $\tau_{\leq 2} \S/\!\!/ \eta^2 \to \tau_{\leq 2}\ku$. Note that the natural comparison map $\S/\eta^2 \to \S/\!\!/ \eta^2$ is $4$-connected, as we are attaching a degree $2$ element \cite[Theorem 1]{beardsley2019}. We therefore conclude that we have a ring map
\[
\tau_{\leq 1}\S \simeq \tau_{\leq 2}\S/\!\!/\eta^2 \to \tau_{\leq 2}\ku.
\]

Now, $\tau_{\leq 2} \ku$ is complex oriented with associated formal group law the multiplicative one. We calculate using {\cite[Lemma 2.1]{Ando_1998}}
\[
\pi_*((\tau_{\leq 2} \ku)^{\tC}) \cong \left(\Z[\beta]/(\beta^2)\right)\! (\!(x)\!)/(2-\beta x)
\] 
where $|x| = 2$. We see that $\pi_0$ is spanned by elements $1$ and $\beta x =2$, and using $0=(2-\beta x)^2 = 4 - 4\beta x$ we see that $4=4\beta x=8$ and so $4=0$.

Since $\pi_0((\tau_{\leq 1}\S)^{\tC})$ fits in the extension
\[
0 \to \pi_0((\Z/2[1])^{\tC}) \to \pi_0((\tau_{\leq 1}\S)^{\tC}) \to \pi_0(\Z^{\tC}) \to 0
\]
it is a group of order $4$. However, it will also admit a ring map to $\pi_0((\tau_{\leq 2} \ku)^{\tC})\cong \Z/4$, and hence must be isomorphic to $\Z/4$ as well.
\end{proof}

\begin{lemma}\label{lem:2trunc}
    $\pi_0((\tau_{\leq 2}\S)^{\tC})\cong \Z/8$.
\end{lemma}
\begin{proof}
    We first argue that $\pi_0((\tau_{\leq 2}\S)^{\tC})$ has order $8$. From the long exact sequence comparing to \cref{lem:1trunc}
    \[
    \Z/2^{\tC}[2]\to (\tau_{\leq 2}\S)^{\tC} \to (\tau_{\leq 1}\S)^{\tC}
    \]
we see $\pi_0((\tau_{\leq 2}\S)^{\tC})$ has order at most $8$. Moreover, we see that $\pi_0((\tau_{\leq 2}\S)^{\tC})$ surjects onto the kernel of a map $\Z/4 \to \Z/2$ by \cref{lem:1trunc}, and is therefore of order at least $2$. If it was of order $2$, there would be a ring map $\Z/2 \to \Z/4$ and so it has to be of order at least $4$. If it was of order $4$, it would admit a ring map to $\Z/4$ and this map must therefore be an isomorphism. This would force the connecting map
\[
{\pi_1(\tau_{\leq 1}\S^{\tC})} \to  {\pi_0(\Z/2[2]^{\tC})} \cong \Z/2
\]
to be surjective. This however fits into the diagram
\[
% https://q.uiver.app/#q=WzAsNSxbMSwxLCJcXHBpXzEoXFx0YXVfe1xcbGVxIDF9IGtvKSJdLFsxLDAsIlxccGlfMShcXHRhdV97XFxsZXEgMX1rb157dENfMn0pIl0sWzAsMSwiXFxwaV8xKFxcdGF1X3tcXGxlcSAyfSBrbykiXSxbMCwwLCJcXHBpXzEoXFx0YXVfe1xcbGVxIDJ9a29ee3RDXzJ9KSJdLFsyLDAsIlxccGlfMChcXFovMlsyXV57dENfMn0pIl0sWzAsMSwiIiwwLHsic3R5bGUiOnsiaGVhZCI6eyJuYW1lIjoiZXBpIn19fV0sWzIsMCwiXFxjb25nIl0sWzIsM10sWzMsMSwiIiwyLHsic3R5bGUiOnsiaGVhZCI6eyJuYW1lIjoiZXBpIn19fV0sWzEsNCwiIiwyLHsic3R5bGUiOnsiaGVhZCI6eyJuYW1lIjoiZXBpIn19fV1d
\begin{tikzcd}
	{\pi_1((\tau_{\leq 2}\S)^{\tC})} & {\pi_1((\tau_{\leq 1}\S)^{\tC})} & {\pi_0(\Z/2[2]^{\tC})} \\
	{\pi_1((\tau_{\leq 2} \S))} & {\pi_1((\tau_{\leq 1} \S))}
	\arrow[two heads, from=1-1, to=1-2]
	\arrow[two heads, from=1-2, to=1-3]
	\arrow[from=2-1, to=1-1]
	\arrow["\cong", from=2-1, to=2-2]
	\arrow[two heads, from=2-2, to=1-2]
\end{tikzcd},
\]
which contradicts $\pi_0(\Z/2[2]^{\tC})\cong \Z/2$. Here surjectivity of the right vertical map follows from the diagram
\[
% https://q.uiver.app/#q=WzAsNSxbMCwwLCJcXHBpXzEoXFxaLzJbMV0pIl0sWzEsMCwiXFxwaV8xKFxcdGF1X3tcXGxlcSAxfSBcXFMpIl0sWzEsMSwiXFxwaV8xKChcXHRhdV97XFxsZXEgMX0gXFxTKV57XFx0Q30pIl0sWzAsMSwiXFxwaV8xKFxcWi8yWzFdXntcXHRDfSkiXSxbMiwxLCJcXHBpXzEoXFxaXntcXHRDfSkiXSxbMCwxLCJcXGNvbmciLDJdLFsxLDIsIiIsMix7InN0eWxlIjp7ImhlYWQiOnsibmFtZSI6ImVwaSJ9fX1dLFswLDMsIlxcY29uZyJdLFszLDIsIiIsMCx7InN0eWxlIjp7ImhlYWQiOnsibmFtZSI6ImVwaSJ9fX1dLFsyLDRdXQ==
\begin{tikzcd}
	{\pi_1(\Z/2[1])} & {\pi_1(\tau_{\leq 1} \S)} & \\
	{\pi_1(\Z/2[1]^{\tC})} & {\pi_1((\tau_{\leq 1} \S)^{\tC})} & {\pi_1(\Z^{\tC}) = 0}
	\arrow["\cong"', from=1-1, to=1-2]
	\arrow["\cong", from=1-1, to=2-1]
	\arrow[two heads, from=1-2, to=2-2]
	\arrow[two heads, from=2-1, to=2-2]
	\arrow["", from=2-2, to=2-3]
\end{tikzcd}.
\]
Thus $\pi_0((\tau_{\leq 2}\S)^{\tC})$ is a group of order $8$, which also establishes that the sequence 
\[
\Z/2 \to \pi_0((\tau_{\leq 2}\S)^{\tC}) \to \Z/4
\]
is short exact. It therefore remains to rule out that this is split. 

To that end, consider the forgetful map $\ku \to \ko$ which induces a map $\tau_{\leq 2} \ku \to \tau_{\leq 2}\ko \simeq \tau_{\leq 2}\S$. Note that $\pi_2(\ku)\to \pi_2(\ko)$ is the non-zero map $\Z\to \Z/2$. 
% Indeed, geometrically this corresponds to the map $\widetilde{\KU}(S^2)\to \widetilde{\KO}(S^2)$ sending the generator $H-1$ to its underlying real bundle $(H-1)_\R$. This is non-trivial, as its second Stiefel-Whitney class satisfies $$w_2(H-1)_\R \equiv c_1(H)\equiv 1 \pmod{2}.$$ 
Now we have the following comparison
\[
% https://q.uiver.app/#q=WzAsNixbMCwwLCJcXHBpXzAoXFxaLzJbMl1ee1xcdEN9KSJdLFswLDEsIlxccGlfMCgoXFx0YXVfe1xcbGVxIDJ9XFxrdSlee1xcdEN9KSJdLFswLDIsIlxccGlfMCgoXFx0YXVfe1xcbGVxIDF9XFxrdSlee1xcdEN9KSJdLFsxLDIsIlxccGlfMCgoXFx0YXVfe1xcbGVxIDF9XFxrbylee1xcdEN9KSJdLFsxLDEsIlxccGlfMCgoXFx0YXVfe1xcbGVxIDJ9XFxrbylee1xcdEN9KSJdLFsxLDAsIlxccGlfMChcXFovMlsyXV57XFx0Q30pIl0sWzAsMV0sWzEsMl0sWzIsM10sWzEsNF0sWzQsM10sWzAsNSwiXFxjb25nIiwyXSxbNSw0XSxbNCw1LCIiLDAseyJvZmZzZXQiOjMsImN1cnZlIjoxLCJzdHlsZSI6eyJib2R5Ijp7Im5hbWUiOiJkYXNoZWQifX19XV0=
\begin{tikzcd}
	{\pi_0(\Z[2]^{\tC})} & {\pi_0(\Z/2[2]^{\tC})} \\
	{\pi_0((\tau_{\leq 2}\ku)^{\tC})} & {\pi_0((\tau_{\leq 2}\ko)^{\tC})} \\
	{\pi_0((\tau_{\leq 1}\ku)^{\tC})} & {\pi_0((\tau_{\leq 1}\ko)^{\tC})}
	\arrow["\cong"', from=1-1, to=1-2]
	\arrow[from=1-1, to=2-1]
	\arrow[from=1-2, to=2-2]
	\arrow[from=2-1, to=2-2]
	\arrow[from=2-1, to=3-1]
	\arrow[shift right=3, curve={height=6pt}, dashed, from=2-2, to=1-2]
	\arrow[from=2-2, to=3-2]
	\arrow[from=3-1, to=3-2]
\end{tikzcd}.
\]
Indeed, if the right sequence were split, we could use this to split the left sequence as well, which is a contradiction (recalling the proof of \cref{lem:1trunc}). Thus we know $\pi_0((\tau_{\leq 2}\S)^{\tC}\cong \Z/8$.
\end{proof}

\begin{proof}[{Proof of \cref{proposition:mod8dedection}}]
    Note that by Ranicki periodicity the map $\L_{4k}^\us(\Z) \to \L_{4k}^\us(\Z/4)$ is isomorphic to the map $\L_0^\us(\Z) \to  \L_{0}^\us(\Z/4)$. It thus suffices to show the claim on $\pi_0$. In this case we will show that the map is given by $$\L_0^\us(\Z) \to \L_0^\us(\Z/4) \to \pi_0(\tau_{\leq 2} \K(\Z/4)^{\tC}).$$

    Consider the commutative diagram
    % https://q.uiver.app/#q=WzAsNixbMCwwLCJcXExeXFx1cyhcXFopIl0sWzEsMCwiXFxMXntcXHVzfShcXFovNCkiXSxbMCwxLCJcXEsoXFxaKV57XFx0Q30iXSxbMSwxLCJcXEsoXFxaLzQpXntcXHRDfSJdLFswLDIsIihcXHRhdV97XFxsZXEgMn1cXEsoXFxaKSlee1xcdEN9Il0sWzEsMiwiKFxcdGF1X3tcXGxlcSAyfVxcSyhcXFovNCkpXntcXHRDfSJdLFs0LDVdLFsyLDRdLFszLDVdLFsyLDNdLFswLDJdLFsxLDNdLFswLDFdXQ==
\[\begin{tikzcd}
	{\L^\us(\Z)} & {\L^{\us}(\Z/4)} \\
	{\K(\Z)^{\tC}} & {\K(\Z/4)^{\tC}} \\
	{\tau_{\leq 2}\K(\Z)^{\tC}} & {\tau_{\leq 2}\K(\Z/4)^{\tC}}
	\arrow[from=1-1, to=1-2]
	\arrow[from=1-1, to=2-1]
	\arrow[from=1-2, to=2-2]
	\arrow[from=2-1, to=2-2]
	\arrow[from=2-1, to=3-1]
	\arrow[from=2-2, to=3-2]
	\arrow[from=3-1, to=3-2]
\end{tikzcd}\]
where the natural transformation $\L \to \K^{\tC}$ is the one described in \cite[Corollary 4.4.13]{9authors2}. Everything here is indeed a ring map, and so on $\pi_0$ the left hand composition is the map $\Z \to \Z/8$, where the fact that the target is $\Z/8$ is exactly \cref{lem:2trunc}. We claim that the bottom map is an equivalence of spectra. Indeed the map $\K(\Z) \to \K(\Z/4)$ is $\gC$-equivariant and so we simply need to check it is an isomorphism on on the first three homotopy groups. Indeed, since $\Z/4$ is a local ring we have isomorphisms
\[
\Z\cong \K_0(\Z)\to \K_0(\Z/4)\cong \Z, \quad \Z^\times \cong \K_1(\Z)  \to \K_1(\Z/4) \cong \Z/4^\times.
\]
Lastly, we know that $\K_2$ is generated by symbols, which for $\Z$ are $\K_2(\Z) \cong \Z/2$ generated by the symbol $\{-1,-1\}$ \cite[Example III.5.2.2]{weibel2013} while $\K_2(\Z/4)\cong \Z/2$ generated by $\{-1,-1\}$ \cite[Exercise III.5.13]{weibel2013}.
\end{proof}

The following corollary is a summarization of our computations.

\begin{corollary}\label{corr:asthetic}
    $\L_0^\us(\Z/4)$ has $\Z/8$ as a direct summand.
\end{corollary}
\begin{proof}
We have the composition 
$$\L^{\ugs}(\Z/4) \to \L^{\us}(\Z/4) \to (\tau_{\leq2} \K(\Z/4))^{\tC}.$$
Taking $\pi_0$ we get a composition $$\Z/8 \to \L^\us_0(\Z/4) \to \Z/8$$ using \cite[Cor. 4.4]{nicolaswittgroups} that $\L_0^\ugs(\Z/4) \cong \W^\us(\Z/4) \cong \Z/8$. Since everything is a map of rings, the composition is an isomorphism giving the desired result.
\end{proof}

\subsection{A counterexample to Land's conjecture}\label{subsection:counterexample}

We will provide a family of counterexamples to \cref{conj:l}. Our counterexamples will be bundles of surfaces over a surface. Since surfaces always have zero signature this amounts to finding a bundle with non-zero signature satisfying the monodromy condition. Indeed we will succeed in constructing bundles satisfying the monodromy assumption where the total space has a signature of 16.

\begin{remark}
    It was Nicolas' \cite{nicolaswittgroups} computations, as used in the proof of \cref{corr:asthetic}, which originally made us expect that \cref{conj:l} might be false.
\end{remark}

Oriented smooth surface bundles with fibre $\Sigma_g$ are classified by the $B\Diff^+(\Sigma_g)$. The group $\pi_0\Diff^+(\Sigma_g)$ acts on $H^1(\Sigma_g, \Z)$ while preserving the intersection pairing, so we get a map $\pi_0\Diff^+(\Sigma_g) \to \Symp_{2g}(\Z)$. Meyer \cite{Meyer1973} showed that there exists some class $[\tau_g] \in H^2(\Symp_{2g}(\Z))$ such that if $\Sigma_{g'} \to B\Diff^+(\Sigma_g)$ classifies a bundle of surfaces over a surface, then the signature of the total space is given by pushing forward the fundamental class of $\Sigma_{g'}$ along the composition $$H_2(\Sigma_{g'})\to H_2(B\Diff^+(\Sigma_g)) \to H_2(B\Symp_{2g}(\Z)) = H_2(\Symp_{2g}(\Z))$$
and pairing it against $[\tau_g]$ to get a class in $H_0(\Symp_{2g}(Z)) = \Z$. 

In light of the conjecture, we are interested in mapping into those components of $\Diff^+(\Sigma_g)$ which lift to $\Symp_{2g}(\Z, 2^k) \coloneqq \ker(\Symp_{2g}(\Z) \to \Symp_{2g}(\Z/2^k))$. We will first find group homology classes which pair against Meyer's class to give something non-zero and we will then lift these to actual manifold bundles. 

To begin, we follow ideas laid out by Benson--Campagnolo--Ranicki--Rovi \cite{Benson2018}.

\begin{lemma}\label{groupTheoryLemma}
	For $g \geq 4$ and for all $k$, there are elements in the image of $$H_2(\Symp_{2g}(\Z, 2^k)) \to H_2(\Symp_{2g}(\Z))$$ which pairs against $[\tau_g]$ to give $8$. 
\end{lemma}

\begin{proof}
	Since $g \geq 3$, we may pick a basis of $H^2(\Symp_{2g}(\Z)) \cong \Z$ such that the Meyer class $[\tau_g]$ corresponds to $4$.

	Let $\iota \colon \Symp_{2g}(\Z, 2^k) \to \Symp_{2g}(\Z)$ be inclusion. Let $x$ be the image of $1$ under the map $H^2(\Symp_{2g}(\Z)) \xrightarrow{ \iota^*} H^2(\Symp_{2g}(\Z, 2^k))$. The image of $\langle x , - \rangle \colon H_2(\Symp_{2g}(\Z, 2^k)) \to H_0(\Symp_{2g}(\Z, 2^k)) \cong \Z$ is some subgroup $d \Z$. We will show that $d$ is either $1$ or $2$. Because $\iota_{*}(\langle x, - \rangle) = \langle[\tau_g], \iota_{*}(-)\rangle$ this will give the desired result.
		
	Now, because $|\Symp_{2g}(\Z/2^k)|$ is finite, there is a transfer map $\mathrm{tr}_\iota \colon H^2(\Symp_{2g}(\Z, 2^k)) \to H^2(\Symp_{2g}(\Z))$ and we get $\mathrm{tr}_\iota x = |\Symp_{2g}(\Z/2^k)|$,
	meaning that $x$ has infinite order. Now the universal coefficient theorem gives the short exact sequence $$0 \to \Ext^1_\Z (H_1(\Symp_{2g}(\Z, 2^k)), \Z) \to H^2(\Symp_{2g}(\Z, 2^k)) \to \Hom(H_2(\Symp_{2g}(\Z, 2^k)), \Z) \to 0.$$
	$H_1(\Symp_{2g}(\Z, 2^k))$ is finite \cite[Corollary 3.6]{Putman2012} and so we get that $\langle x, - \rangle $ is not $0$, being the image of $x$ under the second map in the above sequence. Thus, we deduce that $d$ is non-zero.
	
	The element $1 \in \Z = H^2(\Symp_{2g}(\Z))$ classifies a central extension $$1 \to \Z \to \widetilde \Symp_{2g}(\Z) \to \Symp_{2g}(\Z) \to 1.$$
	Let $\widetilde \Symp_{2g}(\Z, 2^k)$ denote the pullback of this extension along the inclusion $\Symp_{2g}(\Z, 2^k) \to \Symp_{2g}(\Z)$. We have the following five term exact sequence $$H_2(\widetilde \Symp_{2g}(\Z, 2^k)) \!\to\! H_2(\Symp_{2g}(\Z, 2^k)) \!\to\! \Z \!\to\! H_1(\widetilde \Symp_{2g}(\Z, 2^k)) \!\to\! H_1(\Symp_{2g}(\Z, 2^k)) \!\to\! 0$$ 
	with the map $H_2(\Symp_{2g}(\Z, 2^k)) \to \Z$ given by evaluating against the class which classifies the extension, i.e. is $\langle x , - \rangle$ \cite[Theorem 2.4.4]{Neukirch2008}. The image of this map is $d\Z \subseteq \Z$. On the other hand, the next map in the sequence is $$\Z = H_1(\Z) \to H_1(\widetilde \Symp_{2g}(\Z, 2^k)) = \widetilde\Symp_{2g}(\Z, 2^k))/[\widetilde\Symp_{2g}(\Z, 2^k), \widetilde\Symp_{2g}(\Z, 2^k)]$$ and thus $d\Z$ is $[\widetilde \Symp_{2g}(\Z, 2^k), \widetilde \Symp_{2g}(\Z, 2^k)] \cap \Z \subseteq \Z$. Exactness gives $$\Z/d \to H_1(\widetilde \Symp_{2g}(\Z, 2^k)) \to H_1(\Symp_{2g}(\Z, 2^k)) \to 0.$$
	Because $d$ is non-zero, $H_1(\Symp_{2g}(\Z, 2^k))$ being finite gives that $H_1(\widetilde \Symp_{2g}(\Z,2^k))$ is finite. Thus $[\widetilde \Symp_{2g}(\Z, 2^k), \widetilde \Symp_{2g}(\Z, 2^k)]$ has finite index in $\widetilde \Symp_{2g}(\Z, 2^k)$ which in turn has finite index in $\widetilde \Symp_{2g}(\Z)$. For $g \geq 4$ the extension $\widetilde \Symp_{2g}(\Z)$ is the universal central extension and it is a theorem of Deligne \cite{Deligne1978} that every finite index subgroup of $\widetilde \Symp_{2g}(\Z)$ contains the copy of $2\Z \subset \Z$. Thus, $d$ is either $1$ or $2$.
\end{proof}

\begin{remark}
    Let $\Symp_{2g}^\uq(\Z)$ denote the theta subgroup of $\Symp_{2g}(\Z)$, see \cite[p. 9]{Krannich2020}. By \cite[Lemma 3.15]{Krannich2020}, classes in $H_2(\Symp_{2g}^\uq(\Z))$ have signature divisible by $8$. Since for every $k > 0$ we know $\Symp_{2g}(\Z, 2^k) \leq \Symp_{2g}^\uq(\Z)$ we can conclude that the constant $d$ above is equal to $2$.
\end{remark}

We now aim to realize a multiple of the class guaranteed by the above lemma under the map $\pi_0 \Diff^+(\Sigma_g) \to \Symp_{2g}(\Z)$. Let $\Diff^{+}(\Sigma_g, 2^k)$ denote the pullback of $\Diff^+(\Sigma_g)$ along the map $\Symp_{2g}(\Z, 2^k) \to \Symp_{2g}(\Z)$.

\begin{lemma}\label{homologyLemma}
	For $g \geq 4$ there exist elements in the image of $$H_2(\pi_0\Diff^{+}(\Sigma_g, 2^k)) \to H_2(\Symp_{2g}(\Z))$$
	which pair against $[\tau_g]$ to give $16$.
\end{lemma}

\begin{proof}
The map $\pi_0 \Diff^+(\Sigma_g) \to \Symp_{2g}(\Z)$ is surjective with kernel the Torelli group $\mathcal I_g$. This means we have an exact sequence $$1 \to \mathcal I_g \to \pi_0 \Diff^{+}(\Sigma_g, 2^k) \to \Symp_{2g}(\Z, 2^k) \to 1.$$
 We then get the portion of the five term exact sequence
\begin{align*}
    H_2(\pi_0(\Diff^{+}(\Sigma_g, 2^k))) \to H_2(\Symp_{2g}(\Z, 2^k)) &\to H_1(\mathcal I_g)_{\Symp_{2g}(\Z, 2^k)}\\ &\to H_1(\pi_0(\Diff^{+}(\Sigma_g, 2^k))).    
\end{align*}
By work of Putman \cite[Lemma 6.9]{Putman2012}, the kernel of the final map is $\Z/2$ and thus we get a lift for twice the class guaranteed by \cref{groupTheoryLemma}.
\end{proof}

Now we just have to represent our homology class by a manifold bundle.

\begin{theorem}[\cref{maincounterexampletheorem}]
	For any $ g \geq 4$ and for any $k$ there is a bundle $M$ of $\Sigma_g$'s over $\Sigma_{g'}$ whose monodromy with coefficients in $\Z/2^k$ is trivial and such that $\sigma(M) = 16$. In particular, taking $k = 3$ this provides a counterexample to \cref{conj:l}.
\end{theorem}

Indeed our example proves that that the multiplicativity of the signature modulo powers of $2$ greater than $32$ has no relationship with the monodromy of the bundle with coefficients in $\Z/2^k$.

\begin{proof}
	First, the map from $B\Diff^{+}(\Sigma_g, 2^k) \to B \pi_0\Diff^{+}(\Sigma_g, 2^k)$ is a homotopy equivalence \cite{Earle_1967}. Now the map of spectra $M\SO \to \Z$ is 3-connected and thus the there is an oriented bordism class $\Sigma_{g'} \to B\Diff^{+}(\Sigma_g, 2^k)$ which represents the class in $H_2(B\Diff^{+}(\Sigma_g, 2^k))$ which \cref{homologyLemma} guarantees. The bundle $M$ classified by this map was designed to satisfy the desired properties. 
\end{proof}

\bibliography{bibliography.bib}

@article{9authors2,
	author = {Calm{\`e}s, Baptiste and Dotto, Emanuele and Harpaz, Yonatan and Hebestreit, Fabian and Land, Markus and Moi, Kristian and Nardin, Denis and Nikolaus, Thomas and Steimle, Wolfgang},
	doi = {10.4310/acta.2025.n235.n2.a1},
	issn = {1871-2509},
	journal = {Acta Mathematica},
	number = {2},
	pages = {149--400},
	publisher = {International Press of Boston},
	title = {Hermitian {K}-theory for stable $\infty$-categories {II}: {C}obordism categories and additivity},
	url = {http://dx.doi.org/10.4310/acta.2025.n235.n2.a1},
	volume = {235},
	year = {2025}}

@article{9authors3,
	author = {Calm{\`e}s, Baptiste and Dotto, Emanuele and Harpaz, Yonatan and Hebestreit, Fabian and Land, Markus and Moi, Kristian and Nardin, Denis and Nikolaus, Thomas and Steimle, Wolfgang},
	doi = {10.4007/annals.2026.204.1.2},
	issn = {1939-8980},
	journal = {Annals of Mathematics},
	month = July,
	number = {1},
	pages = {119--220},
	publisher = {Annals of Mathematics},
	title = {Hermitian {K}-theory for stable $\infty$-categories {III}: {G}rothendieck--{W}itt groups of rings},
	url = {http://dx.doi.org/10.4007/annals.2026.204.1.2},
	volume = {204},
	year = {2026}}

@article {beardsley2019,
    AUTHOR = {Beardsley, Jonathan},
     TITLE = {A theorem on multiplicative cell attachments with an
              application to {R}avenel's {$X(n)$} spectra},
   JOURNAL = {J. Homotopy Relat. Struct.},
  FJOURNAL = {Journal of Homotopy and Related Structures},
    VOLUME = {14},
      YEAR = {2019},
    NUMBER = {3},
     PAGES = {611--624},
}

@article{Ando_1998,
	author = {Ando, Matthew and Morava, Jack and Sadofsky, Hal},
	doi = {10.2140/gt.1998.2.145},
	issn = {1465-3060},
	journal = {Geometry \& Topology},
	month = aug,
	number = {1},
	pages = {145--174},
	publisher = {Mathematical Sciences Publishers},
	title = {Completions of $\mathbb{Z}/(p)$-{T}ate cohomology of periodic spectra},
	url = {http://dx.doi.org/10.2140/gt.1998.2.145},
	volume = {2},
	year = {1998}}

@book {weibel2013,
    AUTHOR = {Weibel, Charles A.},
     TITLE = {The {$\K$}-book},
    SERIES = {Graduate Studies in Mathematics},
    VOLUME = {145},
      NOTE = {An introduction to algebraic $\K$-theory},
 PUBLISHER = {American Mathematical Society, Providence, RI},
      YEAR = {2013},
     PAGES = {xii+618},
}

@article{Krannich2020,
	author = {Krannich, Manuel},
	doi = {10.1007/s00029-020-00600-7},
	issn = {1420-9020},
	journal = {Selecta Mathematica},
	month = Nov,
	number = {5},
	publisher = {Springer Science and Business Media LLC},
	title = {Mapping class groups of highly connected $(4k+2)$-manifolds},
	url = {http://dx.doi.org/10.1007/s00029-020-00600-7},
	volume = {26},
	year = {2020}}

@book{Neukirch2008,
	author = {Neukirch, J{\"u}rgen and Schmidt, Alexander and Wingberg, Kay},
	doi = {10.1007/978-3-540-37889-1},
	isbn = {9783540378891},
	issn = {2196-9701},
	journal = {Grundlehren der mathematischen Wissenschaften},
	publisher = {Springer Berlin Heidelberg},
	title = {Cohomology of Number Fields},
	url = {http://dx.doi.org/10.1007/978-3-540-37889-1},
	year = {2008}}

@article{Putman2012,
	author = {Putman, Andrew},
	doi = {10.1215/00127094-1548362},
	issn = {0012-7094},
	journal = {Duke Mathematical Journal},
	month = Mar,
	number = {4},
	publisher = {Duke University Press},
	title = {The {P}icard group of the moduli space of curves with level structures},
	url = {http://dx.doi.org/10.1215/00127094-1548362},
	volume = {161},
	year = {2012}}

@article{Meyer1973,
	author = {Meyer, Werner},
	doi = {10.1007/bf01427946},
	issn = {1432-1807},
	journal = {Mathematische Annalen},
	month = Sept,
	number = {3},
	pages = {239--264},
	publisher = {Springer Science and Business Media LLC},
	title = {Die Signatur von Fl\"achenb\"undeln},
	url = {http://dx.doi.org/10.1007/BF01427946},
	volume = {201},
	year = {1973}}

@article{Benson2018,
	author = {Benson, Dave and Campagnolo, Caterina and Ranicki, Andrew and Rovi, Carmen},
	doi = {10.2140/agt.2018.18.4069},
	issn = {1472-2747},
	journal = {Algebraic \& Geometric Topology},
	month = Dec,
	number = {7},
	pages = {4069--4091},
	publisher = {Mathematical Sciences Publishers},
	title = {Cohomology of symplectic groups and {M}eyer's signature theorem},
	url = {http://dx.doi.org/10.2140/agt.2018.18.4069},
	volume = {18},
	year = {2018}}

@article{Deligne1978,
	author = {Deligne, Pierre},
	fjournal = {Comptes Rendus Hebdomadaires des S\'{e}ances de l'Acad\'{e}mie des Sciences. S\'{e}ries A et B},
	issn = {0151-0509},
	journal = {C. R. Acad. Sci. Paris S\'{e}r. A-B},
	mrclass = {20G35 (22E45)},
	mrnumber = {507760},
	mrreviewer = {James\ E.\ Humphreys},
	number = {4},
	pages = {A203--A208},
	title = {Extensions centrales non r\'{e}siduellement finies de groupes arithm\'{e}tiques},
	volume = {287},
	year = {1978}}

@article{CHS,
	author = {Chern, S. S. and Hirzebruch, F. and Serre, J.-P.},
	doi = {10.2307/2033523},
	fjournal = {Proceedings of the American Mathematical Society},
	issn = {0002-9939,1088-6826},
	journal = {Proc. Amer. Math. Soc.},
	mrclass = {55.0X},
	mrnumber = {87943},
	mrreviewer = {M.\ F.\ Atiyah},
	pages = {587--596},
	title = {On the index of a fibered manifold},
	url = {https://doi.org/10.2307/2033523},
	volume = {8},
	year = {1957}}

@incollection{atiyahsign,
	author = {Atiyah, M. F.},
	booktitle = {Global {A}nalysis ({P}apers in {H}onor of {K}. {K}odaira)},
	mrclass = {57.30},
	mrnumber = {254864},
	mrreviewer = {K.\ H.\ Mayer},
	pages = {73--84},
	publisher = {Univ. Tokyo Press, Tokyo},
	title = {The signature of fibre-bundles},
	year = {1969}}

@incollection{hirzebruchsign,
	author = {Hirzebruch, F.},
	booktitle = {Global {A}nalysis ({P}apers in {H}onor of {K}. {K}odaira)},
	mrclass = {57.47},
	mrnumber = {258060},
	mrreviewer = {M.\ F.\ Atiyah},
	pages = {253--265},
	publisher = {Univ. Tokyo Press, Tokyo},
	title = {The signature of ramified coverings},
	year = {1969}}

@article{kodairesign,
	author = {Kodaira, K.},
	fjournal = {Journal d'Analyse Math\'ematique},
	journal = {J. Analyse Math.},
	mrclass = {57.60},
	mrnumber = {216521},
	mrreviewer = {K.\ H.\ Mayer},
	pages = {207--215},
	title = {A certain type of irregular algebraic surfaces},
	volume = {19},
	year = {1967}}

@article{9authors1,
	author = {Calm{\`e}s, Baptiste and Dotto, Emanuele and Harpaz, Yonatan and Hebestreit, Fabian and Land, Markus and Moi, Kristian and Nardin, Denis and Nikolaus, Thomas and Steimle, Wolfgang},
	fjournal = {Selecta Mathematica. New Series},
	issn = {1022-1824,1420-9020},
	journal = {Selecta Math. (N.S.)},
	mrclass = {19G38 (18N99 55U35)},
	mrnumber = {4514986},
	mrreviewer = {Mohamed\ Elhamdadi},
	number = {1},
	pages = {Paper No. 10, 269},
	title = {Hermitian {K}-theory for stable {$\infty$}-categories {I}: {F}oundations},
	volume = {29},
	year = {2023}}

@misc{9authors4,
      title={Hermitian {K}-theory for stable $\infty$-categories {IV}: {K}aroubi--{G}rothendieck--{W}itt theory}, 
      author = {Calm{\`e}s, Baptiste and Dotto, Emanuele and Harpaz, Yonatan and Hebestreit, Fabian and Land, Markus and Moi, Kristian and Nardin, Denis and Nikolaus, Thomas and Steimle, Wolfgang},
      year={2026},
      eprint={2611.13248},
      archivePrefix={arXiv},
      primaryClass={math.KT},
      url={https://arxiv.org/abs/2611.13248}, 
}

@misc{Land2023BIRS,
	author = {Markus Land},
	howpublished = {Video lecture, (BIRS): Spaces of Manifolds: Algebraic and Geometric Approaches},
	note = {Accessed \href{https://archytas2.birs.ca/events/2023/5-day-workshops/23w5017/videos/watch/202311301034-Land.html}{online}},
	title = {Divisibility results for signatures of bundles},
	url = {https://archytas2.birs.ca/events/2023/5-day-workshops/23w5017/videos/watch/202311301034-Land.html},
	year = {2023}}

@article{land2022,
	author = {Land, M.},
	journal = {M\"unster J. Math.},
	number = {1},
	pages = {47--81},
	title = {Reducibility of low dimensional Poincar\'e duality spaces},
	volume = {15},
	year = {2022}}

@unpublished{HA,
	author = {Jacob Lurie},
	note = {Unpublished. Available online at \url{math.ias.edu/~lurie/}},
	title = {Higher algebra},
	year = {2017}}

@unpublished{klausteichner,
	author = {Stephan Klaus and Peter Teichner},
	note = {Unpublished},
	title = {The {C}hern--{H}irezebruch--{S}erre Theorem for the Signature Modulo Eight},
	url = {https://doi.org/10.2140/agt.2018.18.1281},
	year = {2001}}

@article{rovi,
	author = {Rovi, Carmen},
	doi = {10.2140/agt.2018.18.1281},
	fjournal = {Algebraic \& Geometric Topology},
	issn = {1472-2747,1472-2739},
	journal = {Algebr. Geom. Topol.},
	mrclass = {55R10 (55R12)},
	mrnumber = {3784006},
	mrreviewer = {Bang\ Xiao},
	number = {3},
	pages = {1281--1322},
	title = {The nonmultiplicativity of the signature modulo 8 of a fibre bundle is an {A}rf-{K}ervaire invariant},
	url = {https://doi.org/10.2140/agt.2018.18.1281},
	volume = {18},
	year = {2018}}

@article{multmod4,
	author = {Hambleton, Ian and Korzeniewski, Andrew and Ranicki, Andrew},
	doi = {10.2140/gt.2007.11.251},
	fjournal = {Geometry \& Topology},
	issn = {1465-3060,1364-0380},
	journal = {Geom. Topol.},
	mrclass = {55R10 (18G35 19B28 55U15 57Q10 57R19 57R67)},
	mrnumber = {2302493},
	mrreviewer = {Steven\ R.\ Costenoble},
	pages = {251--314},
	title = {The signature of a fibre bundle is multiplicative mod 4},
	url = {https://doi.org/10.2140/gt.2007.11.251},
	volume = {11},
	year = {2007}}

@article{transfer,
	author = {L\"uck, Wolfgang and Ranicki, Andrew},
	doi = {10.1016/0022-4049(92)90003-X},
	fjournal = {Journal of Pure and Applied Algebra},
	issn = {0022-4049,1873-1376},
	journal = {J. Pure Appl. Algebra},
	mrclass = {19J25 (19G24 57R67)},
	mrnumber = {1176019},
	mrreviewer = {Karl\ Heinz\ Dovermann},
	number = {2},
	pages = {139--189},
	title = {Surgery obstructions of fibre bundles},
	url = {https://doi.org/10.1016/0022-4049(92)90003-X},
	volume = {81},
	year = {1992}}

@article{Hebestreit_2026,
	author = {Hebestreit, Fabian and Steimle, Wolfgang and Harpaz, Yonatan},
	doi = {10.1017/fmp.2026.10032},
	issn = {2050-5086},
	journal = {Forum of Mathematics, Pi},
	publisher = {Cambridge University Press (CUP)},
	title = {Stable moduli spaces of Hermitian forms},
	url = {http://dx.doi.org/10.1017/fmp.2026.10032},
	volume = {14},
	year = {2026}}

@article{Earle_1967,
	author = {Earle, C. J. and Eells, J.},
	doi = {10.1090/s0002-9904-1967-11746-4},
	issn = {0273-0979},
	journal = {Bulletin of the American Mathematical Society},
	number = {4},
	pages = {557--559},
	publisher = {American Mathematical Society (AMS)},
	title = {The diffeomorphism group of a compact Riemann surface},
	url = {http://dx.doi.org/10.1090/S0002-9904-1967-11746-4},
	volume = {73},
	year = {1967}}

@article{nicolaswittgroups,
	author = {Nicolas, Marcus},
	doi = {10.2140/akt.2025.10.653},
	issn = {2379-1683},
	journal = {Annals of $\K$-Theory},
	month = Nov,
	number = {4},
	pages = {653--672},
	publisher = {Mathematical Sciences Publishers},
	title = {A presentation of the symmetric {G}rothendieck--{W}itt group of local rings over $\mathbb{F}_2$},
	url = {http://dx.doi.org/10.2140/akt.2025.10.653},
	volume = {10},
	year = {2025}}

@article{cnossentwistedambidexterity,
  author  = {Cnossen, Bastiaan},
  title   = {Twisted ambidexterity in equivariant homotopy theory},
  journal = {Journal of Topology},
  volume  = {19},
  number  = {2},
  pages   = {e70083},
  year    = {2026},
  doi     = {10.1112/topo.70083}
}

@article{familysignature,
	author = {Randal-Williams, Oscar},
	doi = {10.1017/prm.2022.91},
	fjournal = {Proceedings of the Royal Society of Edinburgh. Section A. Mathematics},
	issn = {0308-2105,1473-7124},
	journal = {Proc. Roy. Soc. Edinburgh Sect. A},
	mrclass = {55N22 (57N65 57R22)},
	mrnumber = {4883996},
	number = {6},
	pages = {2024--2067},
	title = {The family signature theorem},
	url = {https://doi.org/10.1017/prm.2022.91},
	volume = {154},
	year = {2024}}

@article{HaugsengHebestreitLinskensNuiten,
  author  = {Haugseng, Rune and Hebestreit, Fabian and Linskens, Sil and Nuiten, Joost},
  title   = {Lax monoidal adjunctions, two-variable fibrations and the calculus of mates},
  journal = {Proceedings of the London Mathematical Society},
  volume  = {127},
  number  = {4},
  pages   = {889--957},
  year    = {2023},
  doi     = {10.1112/plms.12548}
}
\bibliographystyle{mainbibstyle}

\end{document}